\documentclass[12pt]{amsart}
\usepackage{amssymb}
\usepackage{graphicx}
\usepackage{color}
\usepackage{setspace}
\usepackage{longtable}
\usepackage{multirow}
\usepackage{float}
\usepackage{pdflscape}
\usepackage[utf8]{inputenc}
\usepackage[]{fontenc}
\usepackage{lmodern}
\usepackage{hyperref}
\usepackage{orcidlink}
\usepackage{doi}

\newcommand \h {\mathfrak{h}}

\newcommand \s {\mathfrak{s}}

\def\F{\mathbb F}

\def\tr{\operatorname{tr}}
\def\ad{\operatorname{ad}}

\def\dim{\operatorname{dim}}

\def\GL{\operatorname{GL}}

\def\g{\mathfrak g}
\def\gl{\mathfrak{gl}}
\def\h{\mathfrak h}

\def\m{\mathfrak m}

\def\so{\mathfrak{so}}

\theoremstyle{plain}\swapnumbers

\newtheorem{Theorem}{Theorem}[section]
\newtheorem{Lemma}[Theorem]{Lemma}
\newtheorem{Prop}[Theorem]{Proposition}
\newtheorem{Def}[Theorem]{Definition}
\newtheorem{Cor}[Theorem]{Corollary}
\newtheorem{Example}[Theorem]{Example}
\newtheorem{Remark}[Theorem]{Remark}

\title{Non-metric Levi-Civita products on Lie algebras}

\author[Javier R\'andez-Ib\'a\~nez]{Javier R\'andez-Ib\'a\~nez$^{1}$\,\orcidlink{0009-0001-9593-3764}}
\author[Gil Salgado]{Gil Salgado$^{2}$\,\orcidlink{0000-0002-8031-8881}}

\address{(1) Departamento de Matem\'aticas y Computaci\'on, 
Universidad de La Rioja, C/ Madre de Dios 53, Logro\~no, La Rioja
26006,  Spain.}
\email{javier.randez@unirioja.es}

\address{(2) Facultad de Ciencias, UASLP, Av. Chapultepec 1570, Priv. del Pedregal,
CP 78295, San Luis Potos\'{\i}, S.L.P., M\'exico.}
\email{gsalgado@fciencias.uaslp.mx, gil.salgado@gmail.com}



\begin{document}

\begin{abstract}
In this paper, we study Levi-Civita products defined by a nondegenerate
bilinear form, without assuming any kind of symmetry, by means of
Koszul-type identities on a Lie algebra $\g$. We recover and generalize
classical results on when the associated products are flat or define
left-symmetric products on the Lie algebra $\g$. We characterize flat
Levi-Civita products, as well as the well-known Milnor algebras.
\end{abstract}

\maketitle


\section{Introduction}

Let $G$ be a Lie group with Lie algebra $\g$. A left-invariant
pseudo-Riemannian metric on $G$ is the same as a nondegenerate
symmetric bilinear form $B$ on $\g$, and its Levi-Civita connection
is encoded by a product $x\ast y$ on $\g$, determined by the Koszul
formula
\[
  2B(x\ast y,z)=B([x,y],z)-B([y,z],x)+B([z,x],y).
\]
This product is torsion-free, that is, $[x,y]=x\ast y-y\ast x$, and
the left multiplications $L_x$ are skew-symmetric with respect to
$B$. The connection is flat exactly when $L\colon\g\to\gl(\g)$ is a
representation, that is, when $(\g,\ast)$ is a left-symmetric
algebra. In the Riemannian case, a classical theorem of Milnor
\cite{milnor1976curvatures} states that a left-invariant metric is
flat if and only if $\g$ is the orthogonal direct sum of an abelian
ideal and an abelian subalgebra whose adjoint action is skew-adjoint.
For indefinite metrics the picture is much richer, and flat
Levi-Civita products are still being studied in several contexts:
pseudo-Euclidean Lie algebras whose Levi-Civita product is left
Leibniz \cite{benayadi2023pseudo}, flat pseudo-Euclidean Leibniz
superalgebras \cite{benayadi2025flat} and flat quasi-Frobenius Lie
superalgebras \cite{bouarroudj2026flat}.

There is a parallel story on the skew-symmetric side. If $\omega$ is
a nondegenerate $2$-cocycle on $\g$, so that $(\g,\omega)$ is a
symplectic Lie algebra, then the product given by
$\omega(x\cdot y,z)=-\omega(y,[x,z])$ is a torsion-free and flat
product, and $(\g,\cdot)$ is a left-symmetric algebra. Recently, the
Levi-Civita products associated to skew-symmetric forms have been
studied in this setting. Benayadi and El Ouali introduced
pre-symplectic left-symmetric algebras and Milnor pre-symplectic
algebras \cite{benayadi2026pre}, and Zhao and Liu studied the
Levi-Civita products of Leibniz algebras with nondegenerate
skew-symmetric $2$-cocycles \cite{zhao2025levi}. The symmetric
setting has also been studied in \cite{elouali2026kahler} and
the superalgebra case in \cite{benayadi2025flat}. 
Related structures
appear for anti-pre-Lie and Novikov algebras with commutative
$2$-cocycles \cite{liu2022anti} and for left-symmetric products on
cosymplectic Lie algebras \cite{el2024left}. In the latter, the
relevant bilinear forms are neither symmetric nor skew-symmetric.
The relation between general nondegenerate bilinear forms and
left-symmetric structures on Lie algebras has also been considered
by Kato \cite{kato2026non}.

The aim of this paper is to remove any symmetry assumption on the
bilinear form. Let $(A,\cdot)$ be an algebra and $B$ a nondegenerate
bilinear form on $A$. In Section~\ref{sec_preliminaries} we prove
that there is a unique pair of products $(\ast,\circ)$ on $A$ with
$x\cdot y=x\ast y+y\circ x$ and $B(x\ast y,z)=B(x\circ z,y)$, both
given by Koszul-type identities
(Lemma~\ref{lemaproducto} and
Theorem~\ref{theo_uniqueness_Levi_Civita}). For a Lie algebra this
defines the Levi-Civita product associated to $B$, which is the only
torsion-free product with $B(x\ast y,z)=-B(x\ast z,y)$
(Corollary~\ref{cor_Lie_Levi_Civita}). We also introduce the
symplectic product $B(x\cdot y,z)=-B(y,[x,z])$. It is always flat,
and its left multiplication representation is equivalent to the
coadjoint representation of $\g$
(Lemma~\ref{lemma_equivalent_representations}). Conversely, a
left-symmetric algebra arises in this way exactly when its left
multiplication representation is equivalent to the coadjoint one.

In Section~\ref{sec_torsion_free} we show that the symplectic product
is torsion-free if and only if $x\cdot y=-y\ast x$
(Proposition~\ref{prop_symplectic_Civita}). In terms of the
decomposition $B=B_S+B_A$ into symmetric and skew-symmetric parts,
this holds if and only if
$B_S([x,y],z)=B_A([x,y],z)+B_A([y,z],x)+B_A([z,x],y)$
(Proposition~\ref{prop_symplectic_torsion_free}), which is the
condition found in \cite{kato2026non}. It recovers the symplectic
case when $B$ is skew-symmetric, and it forces $\g$ to be abelian
when $B$ is symmetric. We also prove that taking orthogonals gives a
lattice anti-isomorphism between the left ideals of $(\g,\cdot)$ and
the ideals of $\g$ (Proposition~\ref{prop_lattice_isomorphism}), and
we relate the orthogonals of the descending series of $(\g,\cdot)$
with the ascending central series of $\g$
(Proposition~\ref{prop_symplectic_orthogonal_properties}). These
results extend the classical facts on quadratic Lie algebras
\cite{bordemann1997nondegenerate} and are related to right-units in
Frobenius Lie algebras \cite{diatta2012properties}.

In Section~\ref{sec_flat_Levi_Civita} we turn to flat Levi-Civita
products. The Levi-Civita product is anticommutative if and only if
$B([x,y],z)$ is invariant under cyclic permutations, and then
$x\ast y=\frac{1}{2}[x,y]$
(Proposition~\ref{prop_anticommutative_Levi_Civita}). In that case it
is flat exactly when $[[\g,\g],\g]=0$. We give a flatness criterion
in terms of left and right adjoints with respect to $B$, which is
simpler when $B$ is symmetric or skew-symmetric. Following
\cite{benayadi2026pre}, we then define Milnor algebras with respect
to an arbitrary nondegenerate bilinear form. For these algebras,
being left-symmetric, being Novikov and having a Lie commutator
algebra are equivalent conditions
(Proposition~\ref{prop_Milnor_left_symmetric}). We also characterize
the Lie algebras whose Levi-Civita product defines a Milnor algebra
(Proposition~\ref{prop_Milnor_from_Lie}). Finally, we give a purely
algebraic proof of Milnor's theorem \cite{milnor1976curvatures} in
this language.


\section{Preliminaries}\label{sec_preliminaries}

In this article, $\F$ denotes a field of characteristic different 
to $2$ and $\g$ a finite dimensional Lie algebra over the 
field $\F$.

\medskip
Let $(\g,[,])$ be a Lie algebra. Suppose that there is a product on
$\g$ defined by $(x,y)\mapsto x\cdot y$. Associated to this product
we may define the \textit{torsion} and \textit{curvature} 
respectively as
\[
T(x,y) := x \cdot y - y \cdot x - [x,y],
\]
\[
R(x,y)z := x \cdot (y \cdot z) - y \cdot (x \cdot z) - [x,y]\cdot z,
\]
Following the usual conventions, we will say that the product is
\textit{torsion-free} if $T=0$. We will say that the product is
\textit{flat} if $R=0$, in this case we can see that the map
$L\colon\g\to\gl(\g)$ defined by $x\mapsto L_x$, where 
$L_x(y)=x\cdot y$, is a representation of $\g$ into itself.

If $(A,\cdot)$ is an algebra such that
\[
  L_{x\cdot y-y\cdot x}=[L_x,L_y],
\]
we will call it a \textit{left-symmetric} algebra. If $[x,y]=
x\cdot y-y\cdot x$ is the usual commutator, then $(A,[,])$ is a Lie
algebra and the producto $x\cdot y$ is torsion-free and flat. In
fact if $(\g,[,])$ is a Lie algebra and $x\cdot y$ is a torsion
free product then it is flat if and only if $(A,\cdot)$ is 
left-symmetric.
Moreover, the algebra $(A,\cdot)$ is a \textit{Novikov algebra} 
if $(x\cdot y)\cdot z=(x\cdot z)\cdot y$ for all $x,y,z\in A$.

\medskip
Let $(A,\cdot)$ be an algebra and $B\colon A\times A\to\F$ a
bilinear form defined on $A$. Notice that we are not assuming
neither symmetry nor skew-symmetry on the bilinear form $B$.

\medskip

Let $(\ast,\circ)$ be two products on $A$ such that
\[
  x\cdot y = x \ast y + y \circ x \quad \text{and} \quad B(x \ast y, z ) = B( x \circ z, y)
\]
for all $x,y,z\in A$.

\medskip
Using that $x\ast y=x\cdot y-y\circ x$ we obtain
\[
\begin{aligned}
B( x\ast y, z ) & =  B( x\cdot y, z)  - B( y\circ x,z) \\
& =  B( x\cdot y, z)  - B(y \ast z, x) \\
& = B( x\cdot y, z)  - B(y \cdot z, x) + B( z \ast x, y) \\
& = B( x\cdot y, z)  - B(y \cdot z, x) + B( z \cdot x, y) - B(x\ast y, z)
\end{aligned}
\]
which implies
\[
  2 B( x\ast y, z ) = B( x\cdot y, z)  - B(y \cdot z, x) + B( z \cdot x, y).
\]
Using that $x\circ y=x\cdot y- y\ast x$ we conclude that
\[
2 B( x\circ y, z ) = B( x\cdot z, y)  - B(z \cdot y, x) + B( y \cdot x, z).
\]
If in the last equation we exchage $y$ with $z$ we recover
\[
B(x\ast y, z ) = B( x \circ z, y).
\]

\begin{Def} \label{productoLeviCivita}
{\rm
Let $(A,\cdot)$ be an algebra and $B$ a nondegenerate bilinear form
defined on $A$, the only product $(x,y)\mapsto x\cdot y$ defined by
\[
2 B( x\ast y, z ) = B( x\cdot y, z)  - B(y \cdot z, x) + B( z \cdot x, y).
\]
will be called the \textit{Levi-Civita product} on $A$ associated to
$B$.
}
\end{Def}

The proof of the following result is simple

\begin{Lemma} \label{lemaproducto}
  Let $A$ be an vector space,
  $B$ a nondegenerate bilinear form defined on $A$ and
  $(\cdot,\ast,\circ)$ thre products on $A$. Consider the following equalities
\begin{enumerate}
\item\label{item_product_relation} $x\cdot y = x \ast y + y \circ x$,
\item\label{item_bilinear_relation} $B( x \ast y, z ) = B( x \circ z, y)$,
\item\label{item_Koszul1} $2B(x \ast y, z)= B( x\cdot y, z)  - B(y \cdot z, x) + B( z \cdot x, y)$,
\item\label{item_Koszul2} $2 B( x\circ y, z ) = B( x\cdot z, y)  - B(z \cdot y, x) + B( y \cdot x, z).$
\end{enumerate}
If any two of the equalities are satisfied, then all four equalities
are satisfied.
\end{Lemma}

\begin{Remark}
  The equalities \eqref{item_Koszul1} and \eqref{item_Koszul2} in
  the previous lemma are Koszul-type identities.
\end{Remark}

\begin{Cor}\label{cor_commutativity_Levi_Civita}
  Let $A$ be a vector space and $B$ a nondegenerate bilinear 
  form defined on $A$.
  Suppose that $(\cdot,\ast,\circ)$ are three products on $A$
  satisfying items \eqref{item_product_relation} and
  \eqref{item_bilinear_relation} in Lemma~\ref{lemaproducto}. Then
\begin{enumerate}
\item $(A, \cdot)$ is commutative if and only if $x\ast y = x \circ y$.
\item $(A, \cdot)$ is anticommutative if and only if $x\ast y = - x \circ y$.
\end{enumerate}
\end{Cor}
\begin{proof}
  Let $\epsilon=\pm1$ and suppose that $x\cdot y=\epsilon y\cdot x$.
$$
\begin{aligned}
2B(x \ast y, z) & = B( x\cdot y, z)  - B(y \cdot z, x) + B( z \cdot x, y) \\
& = \epsilon (  B( y\cdot x, z)  - B(z \cdot y, x) + B( x \cdot z, y) ) \\
& = 2 B( \epsilon \ x\circ y, z ) 
\end{aligned}
$$
By the nondegeneracy of $B$ we conclude that $x\ast y=\epsilon
x\circ y$.
\end{proof} 

\begin{Theorem}\label{theo_uniqueness_Levi_Civita}
  Let $(A,\cdot)$ be an algebra and $B$ a nondegenerate bilinear
  form on $A$. Then there exist a unique pair of products
  $(\ast,\circ)$ on $A$ such that
\begin{enumerate}
\item $x\cdot y = x \ast y + y \circ x$,
\item $B( x \ast y, z ) = B( x \circ z, y)$.
\end{enumerate}
\end{Theorem}
\begin{proof}
  It is enough to define $x\ast y$ and $x\circ y$ by item
  \eqref{item_Koszul1} and \eqref{item_Koszul2} on
  Lemma~\ref{lemaproducto}.
\end{proof}

\begin{Remark}\label{rem_other_Civita}
  Using Theorem~\ref{theo_uniqueness_Levi_Civita} we can obtain
  three more pairs of interesting products on $(A,\cdot)$ associated
  to $B$.
  \begin{enumerate}
    \item\label{rem_other_Civita1} Consider the opposite product 
      $x\bullet y=y\cdot x$ and
      the products given by the theorem, $(\star,\diamond)$ and 
      consider their opposite products $(\ast,\circ)$ then
    \[
    \begin{gathered}
      x\cdot y=y\bullet x=y\star x+x\diamond y=x\ast y+y\circ x\\
      B(x\ast y,z)=B(y\star x,z)=B(y\diamond z,x)=B(z\circ y,x)
    \end{gathered}
    \]
    \item\label{rem_other_Civita2} Consider the bilinear form $B^s(x,y)=B(y,x)$ then the
      products given by the theorem, $(\ast,\circ)$ verify
    \[
    \begin{gathered}
      x\cdot y=x\ast y+y\circ x\\
      B(x,y\ast z)=B^s(y\ast z,x)=B^s(y\circ z,x)=B(z,y\circ x)
    \end{gathered}
    \]
    \item\label{rem_other_Civita3} Combining the previous items we get a pair of products
      $(\ast,\circ)$ such that
    \[
    \begin{gathered}
      x\cdot y=x\ast y+y\circ x\\
      B(x,y\ast z)=B(y,x\circ z)
    \end{gathered}
    \]
  \end{enumerate}
  Moreover, the uniqueness of the pair of products defined in each
  item follows from the uniquenes in
  Theorem~\ref{theo_uniqueness_Levi_Civita}.
\end{Remark}

As a direct consequence we obtain the following well know result

\begin{Cor}\label{cor_Lie_Levi_Civita}
  Let $(\g,[,])$ be a Lie algebra and $B$ a nondegenerate bilinear
  form on $\g$, then the Levi-Civita product associated to $B$ is
  the only product such that
\begin{enumerate}
\item $[x,y]= x \ast y - y \ast x$,
\item $B( x \ast y , z) = - B( x \ast z, y)$,
\end{enumerate}
for all $x,y,z\in\g$.
\end{Cor}

\begin{Remark}
  If we assume some kind of symmetry, we can rephrase the second
  condition in the corollary. If $B$ is symmetric, the condition 
  $B(x\ast y,z)=-B(x\ast z,y)$ 
  is satisfied if and only if the left multiplication mappings 
  $L_x$ are skew-symmetric with respect to $B$. And if $B$ is 
  skew-symmetric, if and only if they are symmetric.
\end{Remark}

\subsection{Lie algebras}

Let $\g$ be a Lie algebra and $B$ a nondegenerate bilinear form
defined on $\g$. We define a product on $\g$, 
$(x,y)\mapsto x\cdot y$, by
\[
  B( x \cdot y, z ) = - B( y, [x,z]),
\]
for all $z\in\g$. This product satisfies
\[
B( x \cdot y, z) = - B(z \cdot y, x)
\]
for all $x,y,z\in\g$.

\begin{Def}
{\rm
  Let $(\g,[,])$ be a Lie algebra and $B$ a nondegenerate bilinear
  form defined on $\g$. The product $(x,y)\mapsto x\cdot y$ defined 
  by
\[
B( x \cdot y, z ) = - B( y, [x,z]),
\]
will be called the \textit{symplectic product} on $\g$ associated to
$B$.
}
\end{Def}

A symplectic product on $\g$ is torsion-free, that is,
$[x,y]=x\cdot y-y\cdot x$ if and only if
\[
B([x,y],z) + B(x, [z,y]) + B(y, [x,z]) =0.  \leqno{(C)}
\]

And if $B$ is skew-symmetric, the condition is satisfied if and
only if $B$ is a nondegenerate $2$-cocycle.

\medskip
Associated to this product we define $L\colon\g\to\gl(\g)$,
$x\mapsto L_x$ where $L_x\colon\g\to\g$ and $L_x(y)=x\cdot y$.

\begin{Lemma}\label{lemma_left_multiplication_representation}
  Using the notation in the previous paragraph,
  $L\colon\g\to\gl(\g)$ is a representation of $\g$.
\end{Lemma}
\begin{proof}
\[
\begin{aligned}
B( L_{[x,y]} (z), t ) & = - B([x,y]\cdot z , t) = - B(z, [[x,y],t] ) \\
& = - B( z, [[x,t], y]) - B(z, [x, [y,t]] ) \\
& =  B( z, [y, [x,t]] ) - B( z, [x, [y,t]]) \\
& =  B( x \cdot ( y \cdot z), t ) - B( y \cdot (x \cdot z), t) \\
& = B( [L_x, L_y] (z), t)
\end{aligned}
\]
Therefore, $L_{[x,y]} = [L_x, L_y]$.
\end{proof}

As a consquence we easily obtain

\begin{Cor}
  Every symplectic product on a Lie algebra is flat.
\end{Cor}

Trying to symplify the notation, let $L_x^i(y)$, $i=1,2$, the
products defined by $B_i(L_x^i(y),z)=-B_i(y,[x,z])$ 
for $B_1, B_2$ nondegenerate bilinear forms defined on $\g$. 
There is $T\in\GL(\g)$ such that $B_1(x,y)=B_2(T(x),y)$.

\begin{Lemma}\label{lemma_equivalent_representations}
  Let $\g$ be a Lie algebra. Let $B_1,B_2$ be two nondegenerate
  bilinear forms defined on $\g$ and $T\in\GL(\g)$ such that
  $B_1(x,y)=B_2(T(x),y)$. Then the representations
  $L^1,L^2\colon\g\to\gl(\g)$ defined by $B_1$ and $B_2$ are
  equivalent. Furthermore, they are equivalent to the coadjoint
  representation of $\g$.
\end{Lemma}
\begin{proof}
\[
\begin{aligned}
B_2 (T ( L^1_x (y)), z) & = B_1 ( L^1_x (y), z) = - B_1 (y, [x,z] ) \\
& = - B_2 ( T(y), [x,z] ) \\
& = B_2 ( L^2_x (T(y)), z).
\end{aligned}
\]
Therefore $T \circ L^1 = L^2 \circ T$. Now define
$F_{B_1}\colon\g\to\g^*$ by $F_{B_1}(x)(y)=B_1(x,y)$. Then
\[
  B_1(L^1_x(y),z)=-B_1(y,\ad_x(z))=\ad_x^*(F_{B_1}(y)(z)),
\]
so $F_{B_1}\circ L^1=\ad^*\circ F_{B_1}$.
\end{proof}

\begin{Cor}\label{cor_torsion_free_symplectic}
  Let $(\g,[,])$ be a Lie algebra and $B$ a nondegenerate bilinear
  form defined on $\g$. The simplectic product defined by $B$ is
  torsion-free if and only if
\[
B([x,y],z) + B(x, [z,y]) + B(y, [x,z]) =0. 
\]
\end{Cor}

By Lemma~\ref{lemma_left_multiplication_representation} every
symplectic product verifies $L_{[x,y]}=[L_x,L_y]$, if it is also
torsion-free, $[x,y]=x\cdot y-y\cdot x$ and thus 
$L_{x\cdot y-y\cdot x}=[L_x,L_y]$.

\begin{Cor}
  Let $(\g,[,])$ be a Lie algebra, $B$ a nondegenerate bilinear form
  and $x\cdot y$ the associated symplectic product. If the product
  is torsion-free then $(\g,\cdot)$ is a left-symmetric algebra.
\end{Cor}

We may also consider the reverse situation: given $(A,\cdot)$ a
left-symmetric algebra, when is its product $x\cdot y$ a symplectic
product of its commutator algebra $(A,[,])$?

\begin{Prop}
  Let $(A,\cdot)$ be a left-symmetric algebra and $[x,y]=x\cdot
  y-y\cdot x$ its commutator. Then there exists a
  nondegenerate bilinear form $B$ such that
  \[
    B(x\cdot y,z)=-B(y,[x,z])
  \]
  if and only if the representations $L$ and $\ad^*$ are equivalent.
\end{Prop}
\begin{proof}
  If such $B$ exists then $L$ and $\ad^*$ are equivalent by
  Lemma~\ref{lemma_equivalent_representations}.

  If $F\colon A\to A^*$ satisfies $F\circ L=\ad^*\circ F$, define
  the bilinear map $B_F(x,y)=F(x)(y)$ which is nondegenerate since
  $F$ is invertible. Then
  \[
    B_F(x\cdot
    y,z)=F(L_x(y))(z)=\ad^*_x(F(y))(z)=B_F(y,[x,z]).
  \]
\end{proof}

\begin{Remark}
  Similar results can be found in the context of anti-pre-Lie
  algebras in \cite{liu2022anti}.
\end{Remark}

\begin{Prop}
  Let $(\g,[,])$ be a Lie algebra, $B$ a nondegenerate bilinear form
  and $x\cdot y$ the associated symplectic product. Then
  \[
    (x\cdot y)\cdot z=(x\cdot z)\cdot y
  \]
  if and only if 
  \[
    B(x\cdot y,z\cdot t)=B(x\cdot t,z\cdot y).
  \]
\end{Prop}
\begin{proof}
  We have that
  \[
    B((x\cdot y)\cdot z,t)=-B(z,[x\cdot y,t])=B(z,[t,x\cdot y])
    =-B(t\cdot z,x\cdot y).
  \]
  Thus, by nondegeneracy, $(x\cdot y)\cdot z=(x\cdot z)\cdot y$ if
  and only if
  \[
    B(t\cdot z,x\cdot y)=B(t\cdot y,x\cdot z).
  \]
\end{proof}
\begin{Cor}
  Let $(\g,[,])$ be a Lie algebra, B a nondegenerate bilinear form
  and $x\cdot y$ the associeted symplectic product. If the product
  is torsion-free then $(\g,\cdot)$ is a Novikov algebra if and
  only it 
  \[
    B(x\cdot y,z\cdot t)=B(x\cdot t,z\cdot y).
  \]
\end{Cor}

\begin{Remark}
  If $(A,\cdot)$ is an algebra, a quadratic form admitting
  compositions is a quadratic form $q\colon A\to\F$ such that
  $q(x\cdot y)=q(x)q(y)$ (see \cite[Chapter 2]{zhevlakov1982rings}.
  We may consider the associated polar
  form $q(x,y)=q(x+y)-q(x)-q(y)$ and linearize the composition
  property to obtain.
  \[
    q(x\cdot y,z\cdot t)+q(x\cdot t,z\cdot y)=q(x,z)q(y,t).
  \]
  The condition obtained in the previous proposition reminds to the
  permutation of variables in this linearization.
\end{Remark}

\section{Torsion free symplectic products}\label{sec_torsion_free}
In this section $(\g,[,])$ is a Lie algebra, $B$ a nondegenerate
bilinear form, $x\cdot y$ the symplectic product associated to $B$
and $x\ast y$ the Levi-Civita product associated to $B$.

Assume that the symplectic product is torsion-free, then it
satisfies
\[
  [x,y]=x\cdot y-y\cdot x,\quad\text{and}\quad B(x\cdot
  y,z)=-B(z\cdot y,x).
\]
Notice that this conditions are the ones that appear in item
\eqref{rem_other_Civita1} in Remark~\ref{rem_other_Civita} when $A$
is an antisymmetric algebra. Consider now the product 
$x\circ y=-y\cdot x$, it verifies
\[
  \begin{gathered}
    [x,y]=x\cdot y-y\cdot x=x\circ y-y\circ x,\\
    B(x\circ y,z)=-B(y\cdot x,z)=B(z\cdot x,y)=-B(x\circ z,y).
  \end{gathered}
\]
Therefore $x\circ y=-y\cdot x=x\ast y$ is the Levi-Civita product 
associated to $B$.

Conversely, if $x\cdot y=-y\ast x$ it is clear that the symplectic
product is torsion-free. Thus we have just shown

\begin{Prop}\label{prop_symplectic_Civita}
  Let $(\g,[,])$ a Lie algebra, $B$ a nondegenerate bilinear form
  and $x\cdot y$ and $x\ast y$ the symplectic and Levi-Civita
  products associated to $B$ respectively. Then the symplectic
  product is torsion-free if and only if $x\cdot y=-y\ast x$.
\end{Prop}

Now write $B=B_S+B_A$ where $B_S$ and $B_A$ are the symmetric and
skew-symmetric parts of $B$ respectively. We may employ the previous
proposition to derive more conditions for the symplectic product to
be torsion-free.

\begin{Prop}\label{prop_symplectic_torsion_free}
  Let $(\g,[,])$ be a Lie algebra, $B$ a nondegenerate bilinear form
  and $x\cdot y$ the associated symplectic product. The product
  is torsion-free if and only if
  \begin{equation}\label{eq_symplectic_torsion_free}
      B_S([x,y],z)=B_A([x,y],z)+B_A([y,z],x)+B_A([z,x],y).
  \end{equation}
\end{Prop}
\begin{proof}
  By Proposition~\ref{prop_symplectic_Civita} $x\cdot y$ is torsion 
  free if and only if $x\cdot y=-y\ast x$ where $x\ast y$ is the
  Levi-Civita product. This is equivalent to
  \begin{multline*}
    2B(x,[y,z])=-2B(y\cdot x,z)=2B(x\ast y,z)\\
    =B([x,y],z)-B([y,z],x)+B([z,x],y).
  \end{multline*}
  Writing $B$ as the sum of its symmetric and skew-symmetric part
  gives 
  \begin{multline}\label{eq_sym_skew_condition}
    B_S([x,y],z)-3B_S([y,z],x)+B_S([z,x],y)=\\
    -B_A([x,y],z)-B_A([y,z],x)-B_A([z,x],y).
  \end{multline}
  Permuting cyclically the variables and substracting the equations
  results in
  \[
    -4B_S([y,z],x)+4B_S([z,x],y)=0.
  \]
  This shows that
  \begin{equation}\label{eq_symmetric_part_invariant}
    B_S([x,y],z)=B_S([y,z],x)=B_S([z,x],y)
  \end{equation}
  Using this in \eqref{eq_sym_skew_condition} implies
  \eqref{eq_symplectic_torsion_free}.

  Conversely \eqref{eq_symplectic_torsion_free} clearly implies
  \eqref{eq_symmetric_part_invariant} and these two together imply
  \eqref{eq_sym_skew_condition} which is equivalent to $x\cdot
  y=-y\ast x$, finishing the proof.
\end{proof}

\begin{Remark}
  The condition \eqref{eq_symplectic_torsion_free} that appears 
  in the proposition is the same
  condition found in \cite{kato2026non}.
  From this condition it is clear that if $B$ is skew-symmetric
  then the symplectic product is torsion-free if and only if it is 
  a nondegenerate 2-cocycle. 
  
  If $B$ is symmetric, then the only case when the symplectic 
  product is torsion-free is for abelian Lie algebra $(\g,[,])$.

  Also notice that in other works, such as \cite{el2024left}, 
  we can find torsion-free 
  symplectic products associated to bilinear forms that are 
  neither symmetric nor skew-symmetric.
\end{Remark}

\begin{Example}
  Let $(\g,[,])$ be the $2$-dimensional affine Lie algebra with Lie
  bracket given by $[x,y]=y$. Let's see for which bilinear forms is
  the symplectic product torsion free. By
  Corollary~\ref{cor_torsion_free_symplectic} we must have
  \[
    B([x,y],z)+B(x,[z,y])+B(y,[x,z])=0.
  \]
  So
  \[
  \begin{split}
    B([x,y],x)+B(x,[x,y])+B(y,[x,x])&=B(x,y)+B(y,x)=0,\\
    B([x,y],y)+B(x,[y,y])+B(y,[x,y])&=2B(y,y)=0.\\
  \end{split}
  \]
  This shows that the symplectic product associted to $B$ is
  torsion-free if and only if $B(y,y)=0$ and $B(x,y)=-B(y,x)\neq
  0$. If also $B(x,x)=0$ then $B$ is skew-symmetric. Therefore, not
  only the nondegenerate $2$-cocycles induce torsion-free
  symplectic products.
\end{Example}

We end this section giving some properties for the symplectic
products in general. For this purpose, given a bilinear form 
on a vector space $V$ and $U$ a vector subspace, then its left 
and right orthogonal subspaces are
\[
  {}^\perp U=\{x\in V\mid B(x,U)=0\},\quad U^\perp=\{x\in V\mid
  B(U,x)=0\}.
\]

\begin{Prop}\label{prop_lattice_isomorphism}
  Let $(\g,[,])$ be a Lie algebra, $B$ a nondegenerate bilinear form
  and $x\cdot y$ the associated symplectic product. Then we have an
  anti-isomorphism between the lattices of left ideals of
  $(\g,\cdot)$ and the ideals of $(\g,[,])$ given by
  \[
    \begin{split}
      \phi\colon\{\text{Left ideals in $(\g,\cdot)$}\}&\to
      \{\text{Ideals in $(\g,[,])$}\}\\
      I&\mapsto I^\perp,
    \end{split}
  \]
  with inverse mapping
  \[
    \begin{split}
      \phi^{-1}\colon\{\text{Ideals in $(\g,[,])$}\}&\to
      \{\text{Left ideals in $(\g,\cdot)$}\}\\
      J&\mapsto {}^{\perp}J.
    \end{split}
  \]
  Moreover, $I$ is a left ideal of $(\g,\cdot)$ if and only if
  $I^{\perp}\cdot I=0$. Similarly, $J$ is an ideal in $(\g,[,])$ if
  and only if $J\cdot{}^{\perp}J=0$.
\end{Prop}
\begin{proof}
  Let $I$ be a left ideal of $(\g,\cdot)$, then
  \[
    B(I,[\g,I^\perp])=B(\g\cdot I,I^\perp)\subseteq B(I,I^\perp)=0.
  \]
  Therefore $[\g,I^\perp]\subset I^\perp$. Also in this case
  \[
    B(I^{\perp}\cdot I,\g)=B(I,[I^{\perp},\g])\subseteq
    B(I,I^{\perp})=0,
  \]
  and so $I^{\perp}\cdot I=0$. Conversely, if $I^{\perp}\cdot I=0$ 
  then
  \[
    B(\g\cdot I,I^{\perp})=B(I,[\g,I^{\perp}])=B(I,[I^{\perp},\g])
    =B(I^{\perp}\cdot I,\g)=0,
  \]
  so $I$ is a left ideal.

  Now if $J$ is an ideal in $(\g,\cdot)$, then  
  \[
    B(\g\cdot {}^\perp J,J)=B({}^\perp J,[\g,J])\subseteq
    B({}^\perp J,J)=0.
  \]
  Thus $\g\cdot {}^\perp J\subseteq {}^\perp J$. Also
  \[
    B(J\cdot {}^{\perp}J,\g)=B({}^{\perp}J,[J,\g])\subseteq
    B({}^{\perp}J,J)=0,
  \]
  so $J\cdot{}^{\perp}J=0$. Conversely, if $J\cdot{}^{\perp}J=0$ 
  then
  \[
    B({}^{\perp} J,[J,\g])=B(J\cdot{}^{\perp} J,\g)=0,
  \]
  proving that $J$ is an ideal in $(\g,[,])$.

  The fact that the maps are inverse of each other follows from the
  nondegeneracy of $B$ and finite dimensionality of $\g$ and it is
  a lattice anti-isomorphism since taking orthogonals (both left
  and right) swaps intersections with sums.
\end{proof}

Now denote $\g_1=\g$, and $\g_{i+1}=\g\cdot \g_i$ and also
$R_1(\g)=\{x\in\g\mid \g\cdot x=0\}$ and $R_{i+1}(\g)=\{x\in\g\mid
\g\cdot x\in R_i(\g)\}$. Notice that $\g\cdot R_{i+1}(\g)\subseteq
R_i(\g)$ and $\g\cdot R_1(\g)=0$. With these notations we get the following
\begin{Prop}\label{prop_symplectic_orthogonal_properties}
  Let $(\g,[,])$ be a Lie algebra, $B$ a nondegenerate bilinear
  form and $x\cdot y$ the associated symplectic product. Then
  \begin{enumerate}
    \item\label{prop_symplectic_orthogonals1} $(\g_2)^\perp=
      (\g\cdot\g)^\perp=\{x\in\g\mid x\cdot\g=0\}=Z(\g)$.
    \item\label{prop_symplectic_orthogonals2} $(\g_n)^\perp=
      Z_{n-1}(\g)$.
    \item\label{prop_symplectic_orthogonals3}
    $R_{n-1}(\g)={}^{\perp}(\g^{n})$.
    \item\label{prop_symplectic_orthogonals4} If there is $y\in\g$ with $x\cdot y=x$ for all $x\in\g$,
      then $B$ is skew-symmetric.
  \end{enumerate}
  Moreover, if the symplectic product is torsion-free then
  \begin{enumerate}
    \setcounter{enumi}4
    \item\label{prop_symplectic_orthogonals5} $Z(\g,\cdot)=Z(\g)
    =\{x\in\g\mid x\cdot\g=0=\g\cdot x\}$.
  \end{enumerate}
  Here $Z(\g,\cdot)=\{x\in\g\mid x\cdot y=y\cdot x,\,\forall
  y\in\g\}$ is the commutative center of $(\g,\cdot)$.
\end{Prop}
\begin{proof}
  We have that
  \[
    B(x\cdot y,z)=-B(z\cdot y,x)=-B(y,[x,z]),
  \]
  and by nondegeneracy $x\cdot \g=0$ if and only if
  $x\in(\g\cdot\g)^\perp$ if and only if $[x,\g]=0$, proving
  \eqref{prop_symplectic_orthogonals1}. And also
  $\g\cdot y=0$ if and only if $y\in{}^\perp([\g,\g])$ so
  $R_0(\g)={}^{\perp}(\g^2)$. Also
  \[
    B(\g_{n+1},x)=B(\g\cdot \g_n,x)=B(\g_n,[\g,x]).
  \]
  So $x\in (\g_{n+1})^\perp$ if and only if $[\g,x]\subseteq
  (\g_n)^{\perp}=Z_{n-1}(\g)$ if and only if $x\in Z_{n}(\g)$,
  proving \eqref{prop_symplectic_orthogonals2}. For
  \eqref{prop_symplectic_orthogonals3}
  \[
    B(x,\g^{n+1})=B(x,[\g,\g^{n}])=B(\g\cdot x,\g^{n}),
  \]
  so $x\in {}^{\perp}(\g^{n+1})$ if and only if $\g\cdot
  x\subseteq{}^{\perp}(\g^{n})=R_{n-1}(\g)$ if and only if $x\in
  R_{n}(\g)$.

  For \eqref{prop_symplectic_orthogonals4}, if $y\in\g$ is such that $x\cdot y=x$ for all $x\in\g$ then
  \[
    B(x,z)=B(x\cdot y,z)=-B(z\cdot y,x)=-B(z,x).
  \]

  Assume now that the symplectic product is torsion-free, then
  $[x,y]=x\cdot y-y\cdot x$, and thus $Z(\g,\cdot)\subseteq Z(\g)$.
  If $x\in Z(\g)$ then $[x,y]=x\cdot y-y\cdot x$ but by 
  item~\eqref{prop_symplectic_orthogonals1}, $x\cdot \g=0$ so 
  $\g\cdot x=x\cdot\g$ which concludes the final statement.
\end{proof}

  The existence of an element such as those that appear in 
  item~\eqref{prop_symplectic_orthogonals4} 
  appears naturally in the
  study of left-symmetric products on Frobenius Lie algebras
  (see \cite{diatta2012properties}). An element $y\in\g$ such that
  $x\cdot y=x$ for all $x\in\g$ is called a \textit{right-unit}
  and if $z\in\g$ is such that $x\cdot z=0$ for all $x\in\g$, then 
  it is called a \textit{right-nilpotent}. The difference of two right-units
  is always a right-nilpotent element and the right-units can be
  obtained from the principal element of the Frobenius Lie algebra 
  adding right-nilpotent elements. If we denote by $Z_R$ the set of
  right-nilpotent elements, then
  item~\eqref{prop_symplectic_orthogonals3} shows that
  ${}^{\perp}([\g,\g])=Z_R$.

\begin{Remark}
  Notice that these past two results are quite similar to the
  properties of the orthogonal operator on a quadratic Lie algebra.
  In fact, we can generalize them a bit more.

  Let $(A,\cdot)$ be an
  algebra, $B$ a nondegenerate bilinear form and define $x\circ y$
  by $B(x\circ y,z)=-B(y,x\cdot z)$. Then
  Proposition~\ref{prop_lattice_isomorphism} is valid if in the
  correspondence we consider left ideals for both products. For the
  characterization of the ideals we would need commutavity or
  anticommutativity on at least one of the products. For
  Proposition~\ref{prop_symplectic_orthogonal_properties} items
  \eqref{prop_symplectic_orthogonals2} and
  \eqref{prop_symplectic_orthogonals3} hold if we change the
  ascending and descending series $\g^{n}$ and $Z_n(\g)$ by the
  appropiate ascending and descendig series defined by the products
  $x\cdot y$ and $x\circ y$.

  In the case of a quadratic Lie algebra $B$ is a nondegnerate
  symmetric bilinear form satisfying
  \[
    B([x,y],z)=-B(y,[x,z]),
  \]
  so we recover the well know result $([\g,\g])^{\perp}=Z(\g)$ (see
  for instance \cite{bordemann1997nondegenerate}), 
  so it may be considered a special case of these results.
\end{Remark}

\begin{Cor}
  Let $(\g,[,])$ be a Lie algebra, $B$ a nondegenerate bilinear form
  and $x\cdot y$ the associated symplectic product. Then
  $\g\cdot\g=\g$ if and only if $Z(\g)=0$. If the product is also
  torsion-free then $\g\cdot\g=0$ if the only element $x\in\g$ with
  $x\cdot y=y\cdot x$ for all $y\in\g$ is $x=0$.
\end{Cor}

\begin{Prop}
  Let $(\g,[,])$ be a Lie algebra, $B$ a nondegenerate bilinear form
  and $x\cdot y$ the associated symplectic product. Let
  $\varphi\colon\g\to\g$ be a linear isomorphism and
  $B_\varphi(x,y)=B(\varphi^{-1}(x),\varphi^{-1}(y))$ with 
  associated symplectic product $x\circ y$. Then
  $\varphi\colon(\g,\cdot)\to(\g,\circ)$ if an isomorphism if and
  only if $\varphi$ is an automorphism of $(\g,[,])$.
\end{Prop}
\begin{proof}
  The result is a consequence of the identities
  \[
    \begin{split}
      B_\varphi(\varphi(x\cdot y),\varphi(z))=B(x\cdot
      y,z)&=-B(y,[x,z])=-B_\varphi(\varphi(y),\varphi([x,z]))\\
      B_\varphi(\varphi(x)\circ\varphi(y),\varphi(z))&
      =-B_\varphi(\varphi(y),[\varphi(x),\varphi(z)])
    \end{split}
  \]
\end{proof}
\begin{Remark}
  Notice that the previous proposition implies that if $B_1$ and
  $B_2$ are isometric nondegenerate bilinear forms where the
  isomorphism is an automorphism of $(\g,[,])$ then the resulting
  symplectic products are isomorphic. 

  The converse is in general false. For example, if $\g$ is an 
  abelian Lie algebra, in this case all symplectic products are the 
  zero product but not all bilinear forms are isometric.
\end{Remark}

\section{Flat Levi-Civita products}\label{sec_flat_Levi_Civita}
In this section $(\g,[,])$ is a Lie algebra, $B$ a nondegenerate
bilinear form and $x\ast y$ the associated Levi-Civita product. By
Corollary~\ref{cor_commutativity_Levi_Civita} it is clear that the
Levi-Civita products is commutative if and only if it is the zero
product and $\g$ is abelian. The following result characterizes the
Lie algebras with anticommutative Levi-Civita product

\begin{Prop}\label{prop_anticommutative_Levi_Civita}
  Let $(\g,[,])$ be a Lie algebra, $B$ a nondegenerate bilinear form
  and $x\ast y$ the associated Levi-Civita product. Then $x\ast y$
  is anticommutative if and only if 
  \begin{equation}\label{eq_cyclic_bilinear}
    B([x,y],z)=B([y,z],x)=B([z,x],y).
  \end{equation}
  Moreover, this is equivalent to $x\ast y=\frac{1}{2}[x,y]$.
\end{Prop}
\begin{proof}
  Using the expression \eqref{item_Koszul1} in
  Lemma~\ref{lemaproducto} for the Levi-Civita product, the
  anticommutativity is equivalent to
  \begin{multline*}
    B([x,y],z)-B([y,z],x)+B([z,x],y)
    \\=-B([y,x],z)+B([x,z],y)-B([z,y],x).
  \end{multline*}
  This expression is equivalent to $2B([z,x],y)=2B([y,z],x)$
  which is the same as \eqref{eq_cyclic_bilinear}. Moreover
  \begin{multline*}
    2B(x\ast y,z)=B([x,y],z)-B([y,z],x)+B([z,x],y)=B([x,y],z).
  \end{multline*}
  And by nondegeneracy $x\ast y=\frac{1}{2}[x,y]$. The converse is a
  simple computation.
\end{proof}
\begin{Remark}
  Notice that if the bilinear form is invariant, that is,
  $B([x,y],z)=B(x,[y,z])$, then
  \[
    B([x,y],z)=B(x,[y,z])=-B(x,[z,y])=-B([x,z],y)=B([z,x],y).
  \]
  Therefore the invariance and the
  condition~\eqref{eq_cyclic_bilinear} are equivalent.
\end{Remark}

\begin{Cor}
  Let $(\g,[,])$ be Lie algebra, $B$ a nondegenerate bilinear form
  and $x\ast y$ the associated Levi-Civita product. Then the 
  Levi-Civita product is flat and anticommutative if and only if
  $[[\g,\g],\g]=0$ and $B$ satisfies \eqref{eq_cyclic_bilinear}.
\end{Cor}
\begin{proof}
  By the previous proposition $x\ast y$ is antisymmetric if and only
  if $B$ satisfied \eqref{eq_cyclic_bilinear} and in this case
  $x\ast y=\frac{1}{2}[x,y]$. 
  \[
    4(L_{[x,y]}(z)-[L_x,L_y](z))=2[[x,y],z]+[[y,z],x]+[[z,x],y].
  \]
  Thus, by Jacobi's identity, $L_{[x,y]}=[L_x,L_y]$ if and only if
  $[[x,y],z]=~0$.
\end{proof}

\begin{Remark}
  This result shows important differences between the symplectic
  products and the Levi-Civita products. If $(\g,[,])$ is a Lie
  algebra and $B$ is a nondegenerate symmetric invariant bilinear 
  form, by \eqref{eq_symplectic_torsion_free}, the 
  associated symplectic product will be torsion
  free if and only if $\g$ is abelian , meanwhile its Levi-Civita
  product will be flat if and only if $[[\g,\g],\g]=0$.
\end{Remark} 

\begin{Cor}
  Let $(\g,[,])$ be a Lie algebra, $B$ a nondegenerate bilinear form
  and $x\cdot y$ and the associated symplectic product. Then the
  symplectic product is torsion-free and anticommutative if and only
  if
  \[
    \begin{split}
      B_S([x,y],z)&=B_S([y,z],x),\\
      B_A([x,y],z)&=B_A([y,z],x),\\
      B_S([x,y],z)&=3B_A([x,y],z).
    \end{split}
  \]
\end{Cor}
\begin{proof}
  By Proposition~\ref{prop_symplectic_Civita}, $x\cdot y$ is torsion
  free if and only if $x\ast y=-y\cdot x$ is the Levi-Civita product
  associated to $B$, and $x\cdot y$ is antisymmetric if and only if
  $x\ast y$ is. By
  Proposition~\ref{prop_anticommutative_Levi_Civita} the Levi-Civita
  product is anticommutative if and only if
  $B([x,y],z)=B([y,z],x)$. And by
  Proposition~\ref{prop_symplectic_torsion_free} we get
  $B_S([x,y],z)=B_S([y,z],x)$. Together they give
  $B_A([x,y],z)=B_A([y,z],x)$ and by
  \eqref{eq_symplectic_torsion_free} $B_S([x,y],z)=3B_A([x,y],z)$.

  Conversely, if $B_S([x,y],z)=B_S([y,z],x)$ and $B_A([x,y],z)
  =B_A([y,z],x)$ we get $B([x,y],z)=B([y,z],x)$. By
  $B_S([x,y],z)=B_S([y,z],x)$ and $B_S([x,y],z)=3B_A([x,y],z)$ we
  also recover \eqref{eq_symplectic_torsion_free}.
\end{proof}
\begin{Remark}
  If we also assume that the characteristic of $\F$ is not $3$ we
  may remove the condition $B_A([x,y],z)=B_A([y,z],x)$ from the 
  proposition.

  If the characteristic is $3$ we may combine the previous 
  condition with $B_S([x,y],z)=B_S([y,z],x)$ and replace them with
  the equivalent condition $B_S([x,y],z)=0$.
\end{Remark}

If $f\colon\g\to \g$ is a linear endomorphism we may consider 
its left and right adjoint maps given by the expressions
\[
  B(f(x),y)=B(x,f^*(y)),\quad B(x,f(y))=B({}^{*}f(x),y).
\]
Consider also the map defined by the right multiplication
\[
  \begin{split}
    R\colon\g&\to\gl(\g),\\
    x&\mapsto R_x,
  \end{split}
\]
where $R_x(y)=y\ast x$.
With these notations we have the following
\begin{Prop}
  Let $(\g,[,])$ be a Lie algebra, $B$ a nondegenerate bilinear
  form and $x\ast y$ the associated Levi-Civita product. Then
  \begin{enumerate}
    \item\label{item_orthogonal_Levi_Civita1} 
      $(\g\ast\g)^{\perp}=\{x\in\g\mid R_x=0\}=\ker R$.
    \item\label{item_orthogonal_Levi_Civita2} 
      $([\g,\g])^{\perp}=\{x\in\g\mid B(R_x(y),z)-B(R_x(z),y)
      =0\}$.
    \item\label{item_orthogonal_Levi_Civita3} 
      The Levi-Civita product is flat if and only if
      \begin{equation}\label{eq_flat_Levi_Civita}
        L_{[x,y]}={}^{*}L_yL_x-{}^{*}L_xL_y=L_yL_x^{*}-L_xL_y^{*}.
      \end{equation}
  \end{enumerate}
\end{Prop}
\begin{proof}
  By Corollary~\ref{cor_Lie_Levi_Civita} the Levi-Civita product
  satisfies
  \[
    B(x\ast y,z)=-B(x\ast z,y),
  \]
  and so
  \[
    B(\g\ast\g,x)=B(\g\ast x,\g)=B(R_x(\g),\g).
  \]
  By nondegeneracy, $x\in(\g\ast\g)^{\perp}$ if and only if 
  $R_x=0$, proving item~\eqref{item_orthogonal_Levi_Civita1}. For
  item~\eqref{item_orthogonal_Levi_Civita2} we have
  \begin{multline*}
    B([x,y],z)=B(x\ast y-y\ast x,z)\\=B(y\ast z,x)-B(x\ast
    z,y)=B(R_z(y),x)-B(R_z(x),y),
  \end{multline*}
  and so $z\in([\g,\g])^{\perp}$ if and only if
  $B(R_z(x),y)=B(R_z(y),x)$ for all $x,y\in\g$.

  Finally, $x\ast y$ is flat if and only if $L_{[x,y]}=[L_x,L_y]$.
  Also, on one hand we have
  \[
    B(L_{[x,y]}(z),t)=-B(L_{[x,y]}(t),z).
  \]
  And on the other hand
  \[
    \begin{split}
      B([L_x,L_y](z),t)&=B(L_xL_y(z)-L_yL_x(z),t)\\
      &=B(L_y(t),L_x(z))-B(L_x(t),L_y(z))\\
      &=B({}^{*}L_xL_y(t),z)-B({}^{*}L_yL_x(t),z)\\
      &=B(L_y(z),L_x^{*}(t))-B(L_x(z),L_y^{*}(t)\\
      &=B(L_xL_y^{*}(t),z)-B(L_yL_x^{*}(t),z).
    \end{split}
  \]
  Thus the Levi-Civita product is flat if and only if
  \[
    -L_{[x,y]}={}^{*}L_xL_y-{}^{*}L_yL_x=L_xL_y^{*}-L_yL_x^{*}.
  \]
\end{proof}

We will say that $B$ is $\epsilon$-symmetric if $B(x,y)=\epsilon
B(y,x)$, clearly, if $B\neq 0$, this is only possible if 
$\epsilon=\pm1$. In this case the left and right adjoint maps are
the same, ${}^{*}f=f^{*}$, and since
\[
  B(L_x(y),z)=-B(L_x(z),y)=-\epsilon B(y,L_x(z)),
\]
we get $L_x^{*}=-\epsilon L_x$. Using this symmetry we may deduce
\begin{Cor}
  Let $(\g,[,])$ be a Lie algebra, $B$ a nondegenerate 
  $\epsilon$-~symmetric  bilinear form and $x\ast y$ the 
  associated Levi-Civita product. Then
  \begin{enumerate}
    \item $([\g,\g])^{\perp}=\{x\in\g\mid R_x^{*}=\epsilon R_x\}$.
    \item $x\ast y$ is flat if and only if
      \begin{equation}\label{eq_flat_symmetric_Levi_Civita}
        L_{[x,y]}=\epsilon[L_x,L_y].
      \end{equation}
  \end{enumerate}
      Therefore, if $B$ is skew-symmetric, $x\ast y$ is flat 
      if and only if 
      \[
        L_{[x,y]}=0,\quad [L_x,L_y]=0.
      \]
\end{Cor}
\begin{proof}
  Everything follows from the previous proposition using that
  $L_x^{*}=-\epsilon L_x$ and the $\epsilon$-symmetry.

  When $B$ is skew-symmetric, $x\ast y$ is flat if and only if
  $[L_x,L_y]=L_{[x,y]}=-[L_x,L_y]$, if and only if
  $L_{[x,y]}=[L_x,L_y]=0$.
\end{proof}

We can also give a sufficient condition for the isomorphism of two
Levi-Civita products as we did with the symplectic products.

\begin{Prop}
  Let $(\g.[,])$ be a Lie algebra, $B$ a nondegenerate bilinear 
  form and $x\ast y$ the associated Levi-Civita product. Let
  $\varphi\colon\g\to\g$ be a linear isomorphism and
  $B_\varphi(x,y)=B(\varphi^{-1}(x),\varphi^{-1}(y))$ with 
  associated Levi-Civita product $x\star y$. Then
  $\g\colon(\g,\ast)\to(\g,\star)$ is an isomorphism if and only if
  $\varphi$ is an automorphism of $(\g,[,])$.
\end{Prop}
\begin{proof}
  If $\varphi$ is an isomorphism, then 
  \[
    \varphi([x,y])=\varphi(x\ast y-y\ast
    x)=\varphi(x)\star\varphi(y)-\varphi(y)\star\varphi(x)=[\varphi(x),\varphi(y)].
  \]
  So $\varphi$ is an automorphism of $(\g,[,])$.

  Conversely if $\varphi$ is an automorphism
  \begin{multline*}
    2B_{\varphi}(\varphi(x\ast y),\varphi(z))=2B(x\ast y,z)
    \\=B([x,y],z)-B([y,z],x)+B([z,x],y)
    \\=B_\varphi(\varphi([x,y]),\varphi(z))
    -B_\varphi(\varphi([y,z]),\varphi(x))
    +B_\varphi(\varphi([z,x]),\varphi(y))\\
    =B_\varphi([\varphi(x),\varphi(y)],\varphi(z))
    -B_\varphi([\varphi(y),\varphi(z)],\varphi(x))
    +B_\varphi([\varphi(z),\varphi(x)],\varphi(y))\\
    =2B_\varphi(\varphi(x)\star\varphi(y),\varphi(z)).
  \end{multline*}
  Therefore $\varphi(x\ast y)=\varphi(x)\star\varphi(y)$.
\end{proof}
\begin{Remark}
  As what happens with the symplectic products this condition if
  far from necessary to get an isomorphism between Levi-Civita
  products. If $(\g,[,])$ is abelian, any two Levi-Civita products
  are isomorphic (they are the same, $x\ast y=0$) even when then
  bilinear forms are not isometric.
\end{Remark}

\subsection{Milnor algebras}

The study of flat Levi-Civita products is a hard and ongoing topic
in the literature. Some results over different types of algebras
and superalgebras with restrictions over the symmetric on the
bilinear form can be seen in
\cite{benayadi2025flat,benayadi2026pre,bouarroudj2026flat}.
In particular, in \cite{benayadi2026pre} the notion of Milnor
pre-symplectic algebras is introduced with in order to study the
Levi-Civita products of a Lie algebra associated to a
skew-symmetric bilinear form.

Here we extend the definition to any nondegenerate bilinear form.

\begin{Def}
  Let $(A,\ast)$ be an algebra and $B$ a nondegenerate bilinear
  form. We will say that the triple $(A,\ast)$ is a
  \textit{Milnor algebra} with respect to $B$ if
  \[
    B(x\ast y,z)=-B(x\ast z,y),
  \]
  and there is a subspace $I$ such that 
  \begin{enumerate}
    \item\label{item_Milnor1} $I\cap I^{\perp}=0$,
    \item\label{item_Milnor2} $A\ast A\subseteq I$,
    \item\label{item_Milnor3} $I\subseteq\ker L$.
  \end{enumerate}
  Such subspace will be called \textit{Milnor subspace}.
\end{Def}
From the definition its clear that $(A\ast A)\ast A=0$, that is
\begin{equation}\label{eq_triple_prod_zero}
  (x\ast y)\ast z=0,
\end{equation}
for all $x,y,z\in A$. Also, $I$ is an ideal such that $I\ast A=0$.
And by Theorem~\ref{theo_uniqueness_Levi_Civita} $x\ast y$ is the
Levi-Civita product of the commutator algebra $(A,[,])$ associated
with $B$. Since $A\ast A\subseteq I$ then $I^{\perp}\subseteq
(A\ast A)^{\perp}=\ker R=\{x\in A\mid R_x=0\}$ and thus $A\ast
I^{\perp}=0$. Moreover, $A=I\oplus I^{\perp}$ implies that $A\ast
A=(I\oplus I^{\perp})\ast(I\oplus I^{\perp})=I^{\perp}\ast I$.

Write now $\ad_x(y)=[x,y]=x\ast y-y\ast x$, without assuming that
$(A,[,])$ is a Lie algebra. Then, if $x\in I$ then $\ad_x=-R_x$ and
if $x\in I^{\perp}$ then $\ad_x=L_x$. We gather all these
properties in the following result
\begin{Prop}\label{prop_Milnor_algebra_properties}
  Let $(A,\ast)$ be a Milnor algebra with the nondegenerate
  bilinear form $B$ and $I$ a Milnor subspace. Then
  \begin{enumerate}
    \item\label{item_Milnor_property1}  $(x\ast y)\ast z=0$ for 
      all $x,y,z\in A$.
    \item\label{item_Milnor_property2} $I\ast A=0$ and $I$ is a 
      trivial ideal of $(A,\ast)$.
    \item\label{item_Milnor_property3} $A\ast I^{\perp}=0$ and 
      $I^{\perp}$ is a trivial subalgebra of $(A,\ast)$.
    \item\label{item_Milnor_property4} $A\ast A=I^{\perp}\ast I$.
    \item\label{item_Milnor_property5} The left and right 
      multiplication mappings are
      \[
        L_x=\left\{\begin{array}{ll}
            0&\text{if }x\in I,\\
            \ad_x&\text{if }x\in I^{\perp},
        \end{array}\right.,\quad
        R_x=\left\{\begin{array}{ll}
            -\ad_x&\text{if }x\in I,\\
            0&\text{if }x\in I^{\perp},
        \end{array}\right..
      \]
      And thus $B([x,y],z)=-B([x,z],y)$ for all $x\in I^{\perp}$.
  \end{enumerate}
\end{Prop}

Notice also that by item~\eqref{item_Milnor_property1} in 
Proposition~\ref{prop_Milnor_algebra_properties} we have that
\[
  L_{x\ast y-y\ast x}(z)=(x\ast y)\ast z-(y\ast x)\ast z=0,
\]
so $(A,\ast)$ is a left-symmetric algebra if and only if 
$[L_x,L_y]=0$. And thus $(A,[,])$ is a Lie algebra in this case.
Also, if $\{x,y\}\cap I\neq \emptyset$ we always get 
$[L_x,L_y]=0$ by item~\eqref{item_Milnor_property5} in
Proposition~\ref{prop_Milnor_algebra_properties}. 
Since $A=I\oplus I^{\perp}$ we only need to check $[L_x,L_y]=0$ for
$x,y\in I^{\perp}$.

Conversely, if we assume that $(A,[,])$ is a Lie algebra, and
$x,y\in I^{\perp}$ then
\[
  [L_x,L_y]=[\ad_x,\ad_y]=\ad_{[x,y]}=\ad_0=0.
\]
With this we have just proven the following
\begin{Prop}\label{prop_Milnor_left_symmetric}
  Let $(A,\ast)$ be a Milnor algebra, then the following are 
  equivalent
  \begin{enumerate}
    \item $(A,\ast)$ is a left-symmetric algebra.
    \item $(A,\ast)$ is a Novikov algebra.
    \item The commutator algebra $(A,[,])$ is a Lie algebra.
    \item $[L_x,L_y]=0$ for all $x,y\in A$.
  \end{enumerate}
  Moreover, in this case, if $I$ is a Milnor subspace then 
  $I$ is an abelian Lie ideal and $I^{\perp}$ is an abelian Lie 
  subalgebra for the commutator algebra such that
  \begin{enumerate}
    \item $I\cap I^{\perp}=0$,
    \item $A=I\oplus I^{\perp}$,
    \item $B([x,y],z)=-B([x,z],y)$ for all $x\in I^{\perp}$.
  \end{enumerate}
\end{Prop}

This result shows that if $(A,\ast)$ is a left-symmetric Milnor
algebra, then $(A,[,])$ is a Lie algebra and $x\ast y$ is its
Levi-Civita product associated with $B$. Moreover the product is 
flat.

\begin{Cor}
  Let $(A,\ast)$ be a Milnor algebra with respect to the
  nondegenerate bilinear form $B$. Then the following are 
  equivalent
  \begin{enumerate}
    \item $(A,\ast)$ is an associative algebra.
    \item $A\ast(A\ast A)=0$.
    \item $A\ast A\subseteq (A\ast A)^{\perp}$.
  \end{enumerate}
  In this case the Lie algebra $(A,[,])$ is nilpotent with
  $[A,[A,A]]=0$.
\end{Cor}
\begin{Cor}
  Let $(A,\ast)$ be a Milnor algebra with respect to the
  nondegenerate bilinear form $B$. Then $A$ is commutative if and
  only if $x\ast y=0$ for all $x,y\in A$.
\end{Cor}
\begin{Cor}
  Let $(A,\ast)$ be a Milnor algebra with respect to the
  nondegenerate bilinear form $B$. Then $A$ is anticommutative if
  and only if $B([x,y],z)=B([y,z],x)$ and $[A,[A,A]]=0$.
\end{Cor}

Now we want to consider the reverse situation, if $(\g,[,])$ is a
Lie algebra and $B$ a nondegenerate bilinear form with associated
Levi-Civita product $x\ast y$, when is $(\g,\ast)$ a Milnor algebra
associated to $B$?

\begin{Prop}\label{prop_Milnor_from_Lie}
  Let $(\g,[,])$ be a Lie algebra, $B$ a nondegenerate bilinear
  form and $x\ast y$ the associated Levi-Civita product. Then
  $(\g,\ast)$ is a Milnor algebra with respect to $B$ if and only
  if there is an abelian Lie ideal $\h$ and an abelian Lie
  subalgebra $\m$ such that
  \begin{enumerate}
    \item $\h\cap\h^{\perp}=0$,
    \item $\g=\h\oplus\m$,
    \item $B([x,y],z)=-B([x,z],y)$ for all $x\in\m$.
  \end{enumerate}
\end{Prop}
\begin{proof}
  if we assume that $(\g,\ast)$ is a Milnor algebra with $I$ a
  Milnor subspace, then by
  Proposition~\ref{prop_Milnor_left_symmetric} the abelian ideal
  and abelian subalgebra that we are looking for are $I$ and
  $I^{\perp}$.

  Conversely if $\g=\h\oplus\m$ satisfying the properties in the
  result, then the Levi-Civita product is given by
  \[
    2B(x\ast y,z)=B([x,y],z)-B([y,z],x)+B([z,x],y).
  \]
  And it verifies $B(x\ast y,z)=-B(x\ast z,y)$.

  Let $x\in \h$. If $y,z\in\h$ clearly $2B(x\ast y,z)=0$ since $\h$
  is abelian. If $y\in\m$ and $z\in \h$, then 
  $2B(x\ast y,z)=B([z,x],y)=0$. If $y\in \h$ and $z\in\m$, then
  $2B(x\ast y,z)=B([x,y],z)=0$. And if $y,z\in \m$ then
  $2B(x\ast y,z)=B([z,x],y)=-B([z,y],x)=0$ since $\m$ is abelian. 
  Therefore $L_x=0$ for $x\in\h$ and so $\ad_x=-R_x$.

  If $x\in\m$ then $2B(x\ast y,z)=2B([x,y],z)-B([y,z],x)$. If
  $y\in \m$ then $B([y,z],x)=-B([y,x],z)=0$ and simmilarly if
  $z\in\m$. If $y,z\in\h$ then $[y,z]=0$ and thus $B([y,z],x)$.
  Therefore $2B(x\ast y,z)=2B([x,y],z)$ and so $L_x=\ad_x$ for
  $x\in\m$ and so $R_x=0$.

  This implies that $\g\ast\g=[\h,\m]\subseteq\h$. And we finally 
  get
  \begin{enumerate}
    \item $\h\cap\h^{\perp}=0$,
    \item $\g\ast\g\subseteq\h$,
    \item $L_x=0$ for $x\in\h$.
  \end{enumerate}
  So $\h$ is a Milnor subspace and $(\g,\ast)$ is a Milnor algebra.
\end{proof}

We have seen that if $(\g,[,])$ is a Lie algebra, $B$ a
nondegenerate bilinear form and $x\ast y$ the associated
Levi-Civita product, then if $(\g,\ast)$ is a Milnor algebra then
the Levi-Civita product of $(\g,[,])$ is flat. Now we consider the
converse: assuming the Levi-Civita product of $(\g,[,])$ is flat,
is $(\g,\ast)$ a Milnor algebra?

Notice that this situation is pretty restrictive since if
$(\g,\ast)$ is a Milnor algebra, then $(\g\ast \g)\ast\g =0$ and so
$[[\g,\g],[\g,\g]]=0$, that is, $\g$ is solvable with $\g^{(2)}=0$.
But not every left-symmetric Levi-Civita product defines a Milnor
algebra as the following example shows
\begin{Example}
  Consider the Lie algebra $\h=\gl_n$ and the representation of
  $\h$ on itself given by $X\cdot M=-MX$. Then
  $\g=\gl_n\ltimes\gl_n$ is a Lie algebra with Lie bracket
  \[
    [(X,M),(Y,N)]=([X,Y],NY-MX).
  \]
  Consider also the nondegenerate and symmetric biliner form on
  $\g$
  \[
    B((X,M),(Y,N))=\tr(XN)+\tr(MY),
  \]
  And the product $(X,M)\ast(Y,N)=(XY,-NX)$. This is a torsion free
  product since
  \begin{multline*}
    (X,M)\ast(Y,N)-(Y,N)\ast(X,M)=(XY-YX,MY-NX)\\=[(X,M),(Y,N)].
  \end{multline*}
  And also
  \begin{multline*}
    B((X,M)\ast(Y,N),(Z,P))=B((XY,-NX),(Z,P))\\=\tr(XYP)-\tr(NXZ)
  \end{multline*}
  and thus
  \begin{multline*}
    B((X,M)\ast(Y,N),(Z,P))+B((X,M)\ast(Z,P),(Y,N))\\=\tr(XYP)-\tr(NXZ)+\tr(XZN)-\tr(PXY)=0,
  \end{multline*}
  So $\ast$ is the Levi-Civita product of $(\g,[,])$ associated to $B$.
  But this product is not associative since
  \[
    \begin{split}
      ((X,M)\ast(Y,N))\ast(Z,P)&=(XY,-NX)\ast(Z,P)=(XYZ,-PXY),\\
      (X,M)(\ast(Y,N)\ast(Z,P))&=(X,M)\ast(YZ,-PY)=(XYZ,PYX).\\
    \end{split}
  \]
  But the product is left symmetric since
  \begin{multline*}
    L_{(X,M)\ast(Y,N)-(Y,N)\ast(X,M)}(Z,P)
    -[L_{(X,M)},L_{(Y,N)}](Z,P)
    \\=(XYZ,-PXY)-(YXZ,-PYX)-(XYZ,PYX)+(YXZ,PXY)
    \\=(0,0).
  \end{multline*}
  Therefore $\ast$ is a Levi-Civita product such that $(\g,\ast)$
  is left-symmetric algebra but it is not a Milnor algebra since
  $(\g,[,])$ is not a solvable Lie algebra.
\end{Example}

In general, the question is far from easy to answer. Here we just
give a converse result under certain conditions.
\begin{Prop}
  Let $(\g,[,])$ be a Lie algebra, $B$ a nondegenerate bilinear
  form and $x\ast y$ the associated Levi-Civita product. Suppose
  that the subspace $\h=\{x\in\g\mid L_x=0\}=\ker L$ verifies
  $\h\cap\h^{\perp}=0$. Then the following are equivalent
  \begin{enumerate}
    \item $(\g,\ast)$ is a Milnor algebra.
    \item The Levi-Civita product is flat and $(x\ast y)\ast z=0$
      for all $x,y,z\in~\g$.
  \end{enumerate}
\end{Prop}
\begin{proof}
  If $(\g,\ast)$ is a Milnor algebra, the previous results show
  that the Levi-Civita product is flat and $(x\ast y)\ast z$ is
  just item~\eqref{item_Milnor_property1} in
  Proposition~\ref{prop_Milnor_algebra_properties}.

  If the Levi-Civita product is flat, then the left multiplication
  mapping $L\colon\g\to\gl(\g)$ is a representation of $\g$. So
  $\h=\ker L$ is a Lie ideal, and since $[x,y]=L_x(y)-L_y(x)$, it 
  is also abelian. Therefore we have
  \begin{enumerate}
    \item $\h\cap\h^{\perp}=0$ by hypothesis.
    \item $\g\ast\g\subset\h$ since $(\g\ast\g)\ast\g=0$ by 
      hypothesis.
    \item $L_x=$ for all $x\in\h$.
  \end{enumerate}
  Therefore $\h$ is a Milnor subspace and $(\g,\ast)$ a Milnor 
  algebra.
\end{proof}

We end this section with a purely algebraic proof of the result 
due to Milnor using the notation in this article.

\begin{Theorem}[Milnor (1976) \cite{milnor1976curvatures}]
  Let $(\g,[,])$ be a real Lie algebra, $B$ a metric and $x\ast y$
  the associated Levi-Civita product. Then the Levi-Civita product
  is flat if and only if $(\g,\ast)$ is a Milnor algebra.
\end{Theorem}
\begin{proof}
  Once again, if $(\g,\ast)$ is a Milnor algebra we can coclude
  that the Levi-Civita product is flat.

  Now assume that the Levi-Civita product is flat. Notice that
  \[
    B(x\ast y,z)=-B(x\ast z,y)=-B(y,x\ast y),
  \]
  therefore, the multiplication mapping $L\colon\g\to\so(\g,B)$ 
  is a representation and thus $\h=\ker L$ is an abelian ideal 
  of $(\g,[,])$. We
  consider its orthogonal $\h^{\perp}$, then
  $[\h^{\perp},\h]=\h^{\perp}\ast\h-\h\ast\h^{\perp}
  =\h^{\perp}\ast\h$, so $\h^{\perp}\ast\h\subseteq \h$. And
  \[
    B(\h^{\perp}\ast\h^{\perp},\h)
    =B(\h^{\perp}\ast\h,\h^{\perp})=0,
  \]
  and so $\h^{\perp}$ is a subalgebra of $(\g,\ast)$ and also a Lie
  subalgebra. Now consider the restricted representation 
  $L\vert_{\h^{\perp}}\colon\h^{\perp}\to\so(\g,B)$, which is also
  a Lie monomorphism. If $\dim\g\leq 2$ then $\dim\so(\g,B)\leq 1$
  and thus $\h^{\perp}$ would be abelian. If $\dim\g\geq 3$ as $B$
  is a metric, the Killing form of $\so(\g,B)$ is negative
  definite. This induces a negative definite invariant bilinear
  form on $\h^{\perp}$ via $L\vert_{\h^{\perp}}$. This allows us to
  write $\h^{\perp}=\oplus_{k=1}^{t} \m_k$ where each $\m_k$ is a
  simple or $1$-dimensional ideal. Therefore $\h^{\perp}=\s\oplus
  Z(\h^{\perp})$ is a reductive Lie algebra, where $\s$ is a
  semisimple ideal or zero. Suppose that $\s\neq 0$ and consider 
  the representation
  \[
    \phi\colon\s\to\gl(\h^{\perp}),
  \]
  given by $\phi(s)(x)=s\ast x$. And since $(\g,\ast)$ is
  left-symmetric, the inclussion mapping $j\colon\s\to\h^{\perp}$
  satisfies $j([x,y])=[x,y]=x\ast y-y\ast
  x=\phi(x)(j(y))-\phi(y)(j(x))$. By Whitehead's Lemma, there is an
  element $v\in\h^{\perp}$ such that $j(x)=\phi(x)(v)=x\ast v$ for
  all $x\in\s$. Therefore $v\ast x=x\ast v+[v,x]=x+[v,x]$ so
  \[
    0=B(v\ast x,x)=B(x,x)+B(\ad_v(x),x).
  \]
  Consider now $\{x_1,\dots,x_n\}$ and orthonormal basis of $\s$,
  and write $\ad_v(x_i)=\sum_{j=1}^{n}\lambda_{ij}x_j$. Then
  $1=B(x_i,x_i)=-B(\ad_v(x_i),x_i)=-\lambda_{ii}$. Adding over all
  the elements of the basis gives
  \[
    \dim\s=n=-\sum_{i=1}^{n}\lambda_{ii}=-\tr\ad_v.
  \]
  Since $v\in\h^{\perp}=\s\oplus Z(\h^{\perp})$, all elements of
  the center are traceless and the same is true for elements in a
  semisimple Lie algebra. Therefore $n=-\tr\ad_v=0$, contradicting
  that $\s\neq 0$.

  Therefore $\h^{\perp}=Z(\h^{\perp})$ is an abelian Lie
  subalgebra. Take now $x,y\in\h^{\perp}$ then
  \begin{multline*}
    2B(x\ast y,z)=B([x,y],z)-B([y,z],x)+B([z,x],y)
    \\=-B([y,z],x)+B([z,x],y)=0.
  \end{multline*}
  If $z\in\h^{\perp}$ the result is zero since $\h^{\perp}$ is an
  abelian Lie subalgebra and if $z\in\h$ the result is zero since
  $\h$ is a Lie ideal. Therefore $x\ast y=[x,y]$ if
  $x,y\in\h^{\perp}$ and if $x\in\h^{\perp}$ and $y\in\h$ then 
  $[x,y]=x\ast y-y\ast x=x\ast y$. Therefore $L_x=\ad_x$ for
  $x\in\h^{\perp}$.

  We have all we need to conclude the theorem. $\h$ is an abelian
  Lie ideal and $\h^{\perp}$ is an abelian Lie subalgebra such that
  \begin{enumerate}
    \item $\h\cap\h^{\perp}=0$ since $B$ is a metric.
    \item $\g=\h\oplus\h^{\perp}$.
    \item $B([x,y],z)=-B([x,z],y)$ since $[x,y]=x\ast y$.
  \end{enumerate}
  By Proposition~\ref{prop_Milnor_from_Lie} we can conclude that
  $(\g,\ast)$ is a Milnor algebra.
\end{proof}
                           
\section*{Acknowledgements}
JRI: Would like to acknowledge the partial support received 
by grant Fortalece 2023/03 
of ``Comunidad Aut\'onoma de La Rioja'', by grant 
PID2021-123461NB-C21, funded by MCIN/AEI/10.13039/501100011033 
and by ``ERDF: A way of making Europe'', 
by grant PID2025-167827NB-C31 funded by 
MICIU/AEI/10.13039/501100011033 and by 
an FPI-2024 predoctoral research contract of ``Universidad de 
La Rioja''. This work is the result of a visit to ``Facultad de
Ciencias de la Universidad Autónoma de San Luis Potosí'' and would
like to ackowledge the support provided by both the ``Instituto de
Física'' as well as the ``Facultad de Ciencias''.\\
GS: Would like to acknowledge the partial support recieved by
SECIHTI grant CBF-2025-I-1449 and PRODEP grant UASLP-CA-37408.
\section*{Conflict of interest statement.}
The authors declare no conflict of interest.
\section*{Data availability statements.}
Data sharing is not applicable to this article as no datasets were
generated or analysed during the current stuty.
\section*{AI usage statements.}
No generative AI tools were used in the research, proofs, 
computations, or preparation of this manuscript.

\section*{ORCID}
JRI: \orcidlink{0009-0001-9593-3764} https://orcid.org/0009-0001-9593-3764 \\
GS: \orcidlink{0000-0002-8031-8881} https://orcid.org/0000-0002-8031-8881

\newpage

\end{document}